\documentclass[11pt,reqno]{amsart}

\usepackage[T1]{fontenc}
\usepackage{lmodern,mathtools,amssymb,booktabs,array,microtype,needspace}
\usepackage[margin=1in]{geometry}
\usepackage[colorlinks=true,linkcolor=blue!50!black,citecolor=blue!50!black,urlcolor=blue!50!black]{hyperref}
\usepackage{xcolor}
\usepackage{tikz}
\usepackage{graphicx}
\numberwithin{equation}{section}
\newtheorem{theorem}{Theorem}[section]
\newtheorem{definition}[theorem]{Definition}
\newtheorem{proposition}[theorem]{Proposition}
\newtheorem{lemma}[theorem]{Lemma}
\newtheorem{corollary}[theorem]{Corollary}

\theoremstyle{definition}

\title{Ordering -- colouring -- forest}
\author{Mykhaylo Tyomkyn}
\address{Department of Applied Mathematics, Faculty of Mathematics and Physics, Charles University}
\email{tyomkyn@kam.mff.cuni.cz}
\thanks{Supported by GA\v{C}R grant 25-17377S}
\date{}
\begin{document}
\begin{abstract}
We prove that a finite graph admits an orientation without directed cycles and alternating closed trails if and only if it admits a lexicographic partition into two forests. This answers in the affirmative a question of Brakensiek, Dhar, Gao, Gopi and Larson.

The first condition, by a theorem of Bernstein, characterizes independence in the $2$-hyperconnectivity matroid. We therefore obtain a new characterisation of this matroid. We also give a new proof of Bernstein's theorem which avoids tropical geometry and uses only combinatorics and linear algebra. 
\end{abstract}
\maketitle

\section{Introduction}

The $2$-hyperconnectivity matroids $\mathcal{H}_2(n)$ are central objects in multiple areas of mathematical research. They are the algebraic matroids of the Pl\"ucker mapping of the Grassmannian $Gr(2,n)$ and of the rank $2$ skew-symmetric matrix completion~\cite{SingerCucuringu10}. Via tropicalization, they are the matroids of the tree metric completion~\cite{Bernstein, SpeyerSturmfels04, Yu17}. In combinatorial rigidity theory the matroids $\mathcal{H}_2(n)$ describe infinitesimal rigidity of a set of generic points on any non-degenerate conic. The dual of $\mathcal{H}_2(n)$ is the wedge power matroid $W_n(n-2,p)$ describing independence in the exterior square~\cite{BDGGL} (in every characteristic~\cite{TyomkynPlane}).
When restricted to a complete bipartite host graph, $\mathcal{H}_2$ becomes the generic birigidity matroid $BR_{2,2}(m,n)$~\cite{KNN}, whose dual is the generic tensor product of two uniform matroids~\cite{BCDZ, BDGGL, CJJT, Tyomkyn}.

The element set of $\mathcal{H}_2(n)$ is $\binom{[n]}{2}$, so that sets of elements can be viewed as $n$-vertex graphs (we identify graphs with their edge sets and ignore isolated vertices). Moreover, independence in $\mathcal{H}_2(n)$ is determined by the isomorphism type of a graph, and is compatible between different values of $n$. In the terminology of~\cite{TyomkynPlane} the $2$-hyperconnectivity matroids form an (abstract) \emph{$2$-rigidity family} (Kalai, in the paper where he introduced hyperconnectivity~\cite{Kalai85}, used the term hypergraphic sequence). We therefore may speak of $\mathcal{H}_2$-independent graphs, meaning graph isomorphism types\footnote{In a similar way we would say ``a forest is independent in the graphic matroid'', without specifying the host vertex set and the exact copy of the forest on it.}. 

The rank of $\mathcal{H}_2(n)$ is $2n-3$, so every $\mathcal{H}_2$-independent $n$-vertex graph has at most $2n-3$ edges. Among the $\mathcal{H}_2$-independent graphs are several natural and well-studied graph classes: all $2$-degenerate graphs, all cubic graphs without $K_4$ and $K_{3,3}$ components~\cite{TyomkynPlane}, and all $(2,3)$-sparse planar graphs~\cite{CRS} (including the triangle-free planar and a fortiori the bipartite planar graphs).

For a long time a combinatorial characterisation of $\mathcal{H}_2$ remained elusive. This changed with a landmark theorem of Bernstein~\cite{Bernstein}.

\begin{theorem}[\cite{Bernstein}]\label{thm:Bernstein}
	A graph is $\mathcal{H}_2$-independent if and only if it admits an edge-orientation without directed cycles and alternating closed trails.	
\end{theorem}

An orientation like this shall be called a \emph{Bernstein orientation}. 
By a folklore fact, every acyclic graph orientation can be generated as a forward-orientation of a vertex ordering. We shall therefore use the term \emph{Bernstein ordering} for a vertex ordering whose forward edge-orientation is Bernstein. So, every Bernstein orientation is generated by a (not necessarily unique) Bernstein ordering. 

The original proof of Theorem~\ref{thm:Bernstein} used tropical geometry, leaving the question whether there is a proof that uses only combinatorics and linear algebra. We give a first such proof in Section~\ref{sec:bern}. 

For bipartite graphs existence of a Bernstein orientation is equivalent to existence of an edge-colouring as follows; this was observed by Brakensiek, Dhar, Gao, Gopi and Larson~\cite{BDGGL}. Note that in bipartite graphs every alternating closed trail can be broken up into alternating cycles (this is not true in general graphs). So, the Bernstein condition simplifies to: ``no directed or alternating cycles". With this, given a bipartition $(L,R)$ and an orientation of a graph $G$, we can colour each edge red if it is oriented from $L$ to $R$ and blue otherwise. It is not hard to see that the orientation is Bernstein if and only if the resulting colouring has no monochromatic and no colour-alternating cycles. In fact, in this case the colouring will be a lexicographic $2$-forest partition, which we abbreviate to \emph{$2$-ocf}.\footnote{ocf stands for the title of this paper.} 

\begin{definition}
Let $G=(V,E)$ be a graph. An edge-colouring $\kappa: E\rightarrow [k]$ is  lexicographic if there exists an ordering $(v_1,\dots,v_n)$ of $V$ and a colouring $c\colon V\rightarrow [k]$ such that for all $i<j$ we have $\kappa(v_iv_j)=c(v_i)$. A $2$-colouring of $E$ is \emph{$2$-ocf} if it is lexicographic and each colour class is a forest. 
\end{definition}	

\begin{figure}[htbp]
	\centering
	\definecolor{cubeRed}{HTML}{C33642}
	\definecolor{cubeBlue}{HTML}{216CB1}
	\begin{tikzpicture}[
		line width=1.2pt,
		every node/.style={
			circle,
			minimum size=6mm,
			inner sep=0pt,
			font=\small\bfseries,
			text=white
		}
		]
		\node[fill=cubeRed]  (v1) at (-2, 2) {1};
		\node[fill=cubeBlue] (v2) at ( 2, 2) {2};
		\node[fill=cubeRed]  (v3) at ( 2,-2) {3};
		\node[fill=cubeBlue] (v4) at (-2,-2) {4};
		
		\node[fill=cubeBlue] (v5) at (-0.85, 0.85) {5};
		\node[fill=cubeRed]  (v6) at ( 0.85, 0.85) {6};
		\node[fill=cubeBlue] (v7) at ( 0.85,-0.85) {7};
		\node[fill=cubeRed]  (v8) at (-0.85,-0.85) {8};
		
		\draw[cubeRed]
		(v5)--(v1)--(v4)--(v3)--(v7)--(v6)
		(v1)--(v2);
		\draw[cubeBlue]
		(v3)--(v2)--(v6)--(v5)--(v8)--(v4)
		(v8)--(v7);
	\end{tikzpicture}
	\caption{A $2$-ocf colouring of the cube graph.}
\end{figure}
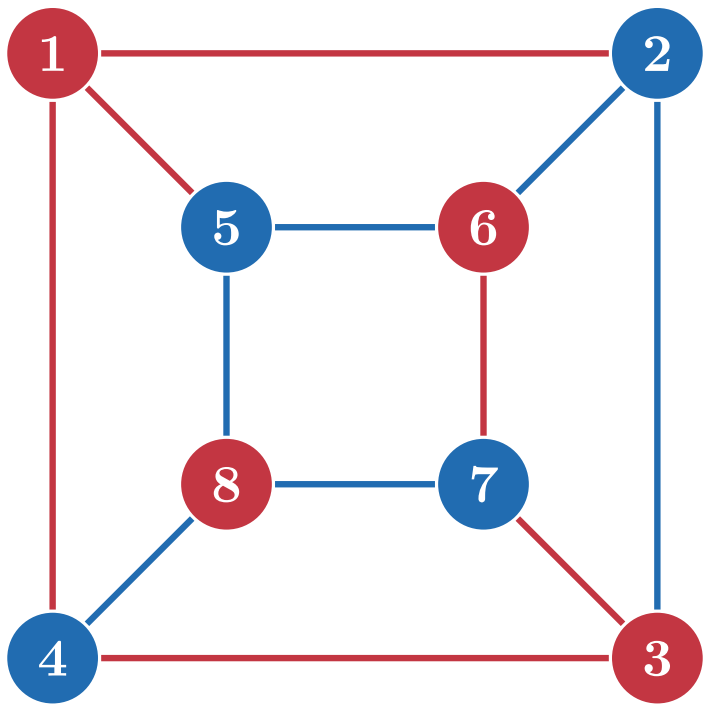

Brakensiek, Dhar, Gao, Gopi and Larson~\cite{BDGGL} asked whether a similar equivalence exists for non-bipartite graphs, where there is no obvious bijection. They showed (using a different language) that $2$-ocf implies $\mathcal{H}_2$-independence, which by Theorem~\ref{thm:Bernstein} gives a Bernstein orientation. This again relied on Bernstein's tropical proof. They then asked the reverse implication as an open question. 

We answer their question in the affirmative. More strongly, we show that a $2$-ocf colouring can be constructed from a Bernstein orientation using the same underlying vertex ordering.  
\begin{theorem}\label{thm:main}
Let $G=([n],E)$ be a graph with a Bernstein ordering. Then there exists a $2$-colouring of $[n]$ that with the same ordering defines a $2$-ocf colouring of $E$. 
\end{theorem}
Thus, our results can be summarized as follows. The proof of each implication below uses solely combinatorics and linear algebra.
\begin{corollary}\label{cor:equiv}
Let $G$ be a finite graph. The following are equivalent
\begin{enumerate}
	\item [(i)] $G$ is $\mathcal{H}_2$-independent.
	\item [(ii)] $G$ admits a Bernstein orientation. 
	\item [(iii)] $G$ admits a $2$-ocf colouring.
\end{enumerate} 
\end{corollary}
A natural next question to ask is what additional properties can be established in Bernstein orientations and $2$-ocf colourings. Chwiedziuk~\cite{Chwiedziuk26} asked whether in an $\mathcal{H}_2$-independent graph one can always find a Bernstein orientation with prescribed source and sink. We answer this in the affirmative.
\begin{theorem}\label{thm:sourcesink}
	Let $G$ be an $\mathcal{H}_2$-independent graph and let $s$ and $t$ be distinct vertices of $G$. Then $G$ admits a Bernstein ordering in which $s$ is the first and $t$ the last vertex. Consequently, $G$ admits a $2$-ocf colouring in which $s$ is the first and $t$ the last vertex.
\end{theorem}
\subsection*{AI statement}
The proofs were found by ChatGPT after prolonged conversations. I simplified and wrote them down in my own words. I used ChatGPT to draw the figures and to check for correctness and typos, but not to `improve presentation'. All awkward phrasings are mine.
\section{Preliminaries}\label{sec:prelim}
\subsection*{Preparing the matrix}

We first recall the most commonly used definition of $\mathcal{H}_2(n)$  (see e.g.~\cite{CRS, JT, TyomkynPlane}). Define $M_n$ to be the following $\binom{n}{2}\times 2n$-matrix over the function field $\mathbb{Q}(x_1,\dots,x_n,y_1,\dots,y_n)$. The rows of $M_n$ are indexed with $\binom{[n]}{2}$ while the columns are indexed with $X_1,\dots,X_n,Y_1,\dots,Y_n$. For each $1\leq i<j\leq n$, in row indexed $ij$, the non-zero entries are in columns $X_i,X_j,Y_i,Y_j$ and equal $x_j,-x_i,y_j,-y_i$ respectively. We set $\mathcal{H}_2(n)$ to be the row matroid of $M_n$. Below, as an example, is the matrix $M_4$.

\[
M_4=
\bordermatrix{
	& X_1 & X_2 & X_3 & X_4 & Y_1 & Y_2 & Y_3 & Y_4 \cr
	\noalign{\vskip3pt}
	12 & x_2 & -x_1 & 0 & 0 & y_2 & -y_1 & 0 & 0 \cr
	\noalign{\vskip3pt}
	13 & x_3 & 0 & -x_1 & 0 & y_3 & 0 & -y_1 & 0 \cr
	\noalign{\vskip3pt}
	14 & x_4 & 0 & 0 & -x_1 & y_4 & 0 & 0 & -y_1 \cr
	\noalign{\vskip3pt}
	23 & 0 & x_3 & -x_2 & 0 & 0 & y_3 & -y_2 & 0 \cr
	\noalign{\vskip3pt}
	24 & 0 & x_4 & 0 & -x_2 & 0 & y_4 & 0 & -y_2 \cr
	\noalign{\vskip3pt}
	34 & 0 & 0 & x_4 & -x_3 & 0 & 0 & y_4 & -y_3 \cr
}.
\]

Next we show that all the $x$-variables can be set to $1$; this is  well-known (see e.g.~\cite{CRS}). For each $i\in [n]$ put $t_i=y_i/x_i$.  Multiply columns $X_i$
and $Y_i$ by $x_i$, and divide each row $ij$ by $x_ix_j$.
The entries in columns $X_i,X_j,Y_i,Y_j$ of row $ij$ become
$1,-1,t_j,-t_i$, respectively. 

These row and column scalings preserve independence of every set of rows, and therefore do not change the row matroid.
Moreover, $t_1,\dots,t_n$ are algebraically independent, so the
resulting matrix $M'_n$ represents $\mathcal{H}_2(n)$ over
$\mathbb{Q}(t_1,\dots,t_n)$. Below is an illustration for $n=4$.
\[
M'_4=
\bordermatrix{
	& X_1 & X_2 & X_3 & X_4 & Y_1 & Y_2 & Y_3 & Y_4 \cr
	\noalign{\vskip3pt}
	12 & 1 & -1 & 0 & 0 & t_2 & -t_1 & 0 & 0 \cr
	\noalign{\vskip3pt}
	13 & 1 & 0 & -1 & 0 & t_3 & 0 & -t_1 & 0 \cr
	\noalign{\vskip3pt}
	14 & 1 & 0 & 0 & -1 & t_4 & 0 & 0 & -t_1 \cr
	\noalign{\vskip3pt}
	23 & 0 & 1 & -1 & 0 & 0 & t_3 & -t_2 & 0 \cr
	\noalign{\vskip3pt}
	24 & 0 & 1 & 0 & -1 & 0 & t_4 & 0 & -t_2 \cr
	\noalign{\vskip3pt}
	34 & 0 & 0 & 1 & -1 & 0 & 0 & t_4 & -t_3 \cr
}.
\]
In our last step in preparing the matrix, for each $i\in[n]$, replace the columns $X_i$ and $Y_i$ of $M'_n$
by $t_iX_i-Y_i$ and $X_i$, respectively. Then divide each row $ij$,
where $i<j$, by $t_i-t_j$. These operations preserve independence of every set of rows.

The resulting matrix $M''_n$ has in row $ij$ the entries $1,1,1/(t_i-t_j)$ and $1/(t_j-t_i)$ in columns $X_i,X_j,Y_i$ and $Y_j$ respectively, and all remaining entries are zero. For an illustration, we display $M''_4$.
\[
M''_4=
\bordermatrix{
	& X_1 & X_2 & X_3 & X_4 & Y_1 & Y_2 & Y_3 & Y_4 \cr
	\noalign{\vskip3pt}
	12 & 1 & 1 & 0 & 0 & \frac{1}{t_1-t_2} & \frac{1}{t_2-t_1} & 0 & 0 \cr
	\noalign{\vskip3pt}
	13 & 1 & 0 & 1 & 0 & \frac{1}{t_1-t_3} & 0 & \frac{1}{t_3-t_1} & 0 \cr
	\noalign{\vskip3pt}
	14 & 1 & 0 & 0 & 1 & \frac{1}{t_1-t_4} & 0 & 0 & \frac{1}{t_4-t_1} \cr
	\noalign{\vskip3pt}
	23 & 0 & 1 & 1 & 0 & 0 & \frac{1}{t_2-t_3} & \frac{1}{t_3-t_2} & 0 \cr
	\noalign{\vskip3pt}
	24 & 0 & 1 & 0 & 1 & 0 & \frac{1}{t_2-t_4} & 0 & \frac{1}{t_4-t_2} \cr
	\noalign{\vskip3pt}
	34 & 0 & 0 & 1 & 1 & 0 & 0 & \frac{1}{t_3-t_4} & \frac{1}{t_4-t_3} \cr
}.
\]
Equivalently, instead of working over $\mathbb Q(t_1,\dots,t_n)$ one may work over $\mathbb C$ and set $t_1,\dots,t_n$ to be \emph{generic} values, i.e. complex numbers such that $t_1,\dots,t_n$ are algebraically independent over $\mathbb Q$. 

\subsection*{Split graphs}

Given a graph $G=([n],E)$ and a vertex ordering $(v_1,\dots,v_n)$, define the (undirected) \emph{split graph} $G^s=G^s(v_1,\dots,v_n)$
as follows. For each $1< i<n$ create two vertices $v_i^-$ and $v_i^+$, and create single vertices $v_1^+$ and $v_n^-$.
 For every edge $v_iv_j, i<j$ of $G$ introduce an edge of $G^s$ between $v_i^+$ and $v_j^-$. It is easy to see~\cite{TyomkynPlane, Chwiedziuk26} that $(v_1,\dots,v_n)$ is a Bernstein ordering if and only if $G^s(v_1,\dots,v_n)$ is a forest. Therefore, the ordering $(v_1,\dots,v_n)$ is Bernstein if and only if $G^s$ is independent in the graphic matroid on the vertex set $v_1^+,\dots,v_{n-1}^+,v_2^-,\dots,v_n^-$. Since $G^s$ is bipartite, to check for this independence we may use the unsigned incidence matrix of $G^s$. Let us summarize.

\begin{proposition}\label{prop:bernsplit}
	Let $G=([n],E)$ be a graph and $G^s$ its split graph with respect to an  ordering $(v_1,\dots,v_n)$. 
	Then the ordering is Bernstein if and only if the incidence matrix of $G^s$ has rank $|E|$. 
\end{proposition}
Note that $G^s$ has $2n-2$ vertices and $|E|$ edges. This has an important consequence when $G$ is an $\mathcal{H}_2$-base, i.e. $|E|=2n-3$ -- in this case the forest $G^s$ is actually a spanning tree. 

We shall also need a second type of split graph $G^c$, associated with colourings. Suppose we have a graph $G=([n],E)$, an ordering $(v_1,\dots,v_n)$ of $[n]$ and, with this ordering, a lexicographic red-blue edge-colouring of $G$ such that (without loss of generality) $v_1$ is red. We create for every $1<i<n$ two vertices $v_i^R$ and $v_i^B$. For $i=1$ we create a single vertex $v_1^R$ and for $i=n$ a single vertex $v^{RB}_n$. For every edge $v_iv_j, i<j$, if $v_i$ is red, introduce an edge of $G^c$ between $v_i^R$ and $v_j^R$, and if $v_i$ is blue, an edge between $v_i^B$ and $v_j^B$. We use $v^{RB}_n=v_n^R=v_n^B$ for this purpose. Note that the edge-colouring of $G$ is $2$-ocf if and only if $G^c$ is a forest. 
\section{An elementary proof of Bernstein's theorem}\label{sec:bern}

The direction that Bernstein orientability implies $\mathcal{H}_2$-independence was proved combinatorially in~\cite{TyomkynPlane}, and we will also obtain it via Theorem~\ref{thm:main}. Our goal in this section is to prove the harder direction, that every $\mathcal{H}_2$-independent graph has a Bernstein orientation. 
 
	Suppose to this end that $G=([n],E)$ is $\mathcal{H}_2$-independent, with $|E|=m$. In Section~\ref{sec:prelim} we established that there exist distinct $t_1,\dots,t_n \in \mathbb C$ such that the rows of $G$ in $M''_n(t_1,\dots,t_n)$ (the matrix $M''_n$ with the actual values of $t_i$ substituted) are linearly independent over $\mathbb{C}$.  
 				
 		Given an integer $0\leq k \leq n$ and a sequence of distinct vertices $(v_1,\dots,v_k)\in [n]^k$, 
 		define the $m\times n$ matrix $B_k=B_k(v_1,\dots,v_k)$ over $\mathbb{C}(x)$ as follows. 
 		The rows and columns of $B_k$ are indexed by $E$ and $[n]$ respectively. 
 		In the row $ij$ the entries in columns $i$ and $j$ are according to the table below, using  $R=[n]\setminus \{v_1,\dots,v_k\}$.
\[
\begin{array}{c|cc}
	& i & j \\ \hline
	\{i,j\}\subseteq R
	& \dfrac{t_i-x}{t_i-t_j} & \dfrac{t_j-x}{t_j-t_i} \\
	i=v_p, \ j\in R\cup\{v_q:q>p\} & 0 & 1 \\
		\noalign{\vskip3pt}
		j=v_p, \ i\in R\cup\{v_q:q>p\} & 1 & 0\\
\end{array}
\]
 	The remaining entries are $0$. Let $C_k=C_k(v_1,\dots,v_k)$ be the $m\times 2n$-matrix $[A\mid B_k]$ where $A$ is the incidence matrix of $G$. The indexing shifts, so that the columns of $B_k$ within $C_k$ are now indexed $n+1,\dots,2n$.
 	
\begin{lemma}\label{lem:samepoly}
Given distinct vertices $v_1,\dots , v_{k}$ and $v_{k+1}=i$, substituting $x=t_i$ in $C_k$ and $C_{k+1}$ gives the same matrix. 	
\end{lemma}	 	
\begin{proof}
The only entries where $C_k$ and $C_{k+1}$ differ are in rows $ij$ with $j\notin \{v_1,\dots,v_k\}$. In those rows the matrix $C_k$ has entries $(t_i-x)/(t_i-t_j)$ and $(t_j-x)/(t_j-t_i)$ in columns $n+i$ and $n+j$ respectively, while $C_{k+1}$ has $0$ and $1$ in the same places. So, substituting $x=t_i$ makes these entries equal.
\end{proof} 
 \begin{lemma}\label{lem:bernfinal}
If $C_n(v_1,\dots,v_n)$ has rank $m$ then $G$ is Bernstein-orientable.
 \end{lemma}	
 \begin{proof}
After vertex relabelling, we can view $C=C_n$ as $[A\mid B]$, where $A$ is the incidence matrix of $G$, and $B$ is the matrix of the same indexing that, for every $ij \in E, i<j$, has in row $ij$ entry $1$ in column $j$ and zeroes elsewhere. That is, each row $ij$ of $C$ has $1$-entries precisely in columns $i,j$ and $n+j$. Hence, in the matrix $C'=[A-B\mid B]$, which has the same row matroid, the same row has $1$-entries precisely in columns $i$ and $n+j$.  

In particular, columns $n$ and $n+1$ of $C'$ are all-zero, and we may ignore them. The remaining columns form, up to a column permutation, the unsigned incidence matrix of the split graph $G^s$ in the canonical order. Indeed, take $(v_1,\dots,v_n)=(1,\dots,n)$, interpret columns $1,\dots,n-1$ of $C'$ as $v_1^+,\dots v_{n-1}^+$ and columns $n+2,\dots,2n$ as $v_2^-,\dots,v_n^-$. Then in row $ij, i<j$ we have $1$-entries precisely in the columns $v_i^+$ and $v_j^-$. 

Hence, by Proposition~\ref{prop:bernsplit}, $G$ is Bernstein-orientable. 
\end{proof}
 We now claim that there exists an ordering $(v_1,\dots,v_n)$ of $[n]$ such that for every $0\leq k\leq n$ the matrix $C_k=C_k(v_1,\dots,v_k)$ has rank $m$ over $\mathbb{C}(x)$. We will construct this ordering inductively. For $k=0$ after dividing for each $i$ the $n+i$-th column of $C_0=C_0(\emptyset)$ by $t_i-x$ we obtain the submatrix of $M''_n(t_1,\dots,t_n)$ indexed by the rows of $G$, which by assumption has rank $m$. In particular, there exists an  invertible $m\times m$ submatrix $D_0$ of $C_0$; note that $D_0$ uses all rows of $C_0$ but only a subset of the columns. For every $0\leq k\leq n$ we define $D_k$ to be the $m\times m$ submatrix of $C_k$ using exactly the same columns -- the columns are fixed with $D_0$ and therefore do not depend on the ordering. In the constructed ordering every $D_k$ will be invertible, and thus every $C_k$ will have full rank.
 
Let $0\le k<n$ and suppose that we have found
$(v_1,\dots,v_k)$ so that $D_k$ has rank $m$. This means, its determinant $F_k(x)=\det D_k$ is a nonzero polynomial. We show that $\deg F_k< n-k$. Indeed, we may write $C_k=P_k+xQ_k$,
where $P_k$ and $Q_k$ have constant complex entries.
The nonzero entries of $Q_k$ are in rows
$ij$ with $i,j\in R_k=[n]\setminus\{v_1,\dots,v_k\}$ and those entries are
$$
(Q_k)_{ij,n+i}=-\frac{1}{t_i-t_j} \ \ \text{ and } \ \ 
(Q_k)_{ij,n+j}=\frac{1}{t_i-t_j}.
$$
Therefore, all columns of $Q_k$ outside
$\{n+i:i\in R_k\}$ are $0$, and the columns indexed by $\{n+i:i\in R_k\}$ sum to $0$, and so $\operatorname{rank}Q_k< |R_k|= n-k$.

Since $C_k=P_k+xQ_k$, multilinearity of the determinant in the columns expresses $F_k(x)$ as a sum of determinants. In each
summand, every column comes either from $P_k$ or from $xQ_k$. In this expansion any summand with at least $n-k$ columns from $xQ_k$ vanishes, because $\operatorname{rank}Q_k< n-k$ makes those columns
linearly dependent. The remaining summands give a polynomial in $x$ of degree less than $n-k$.

Having established that $F_k(x)$ is a non-zero polynomial of degree less than $n-k$, and since $|R_k|=n-k$, we can choose $i\in R_k$ such that $F_k(t_i)\ne0$, and set $v_{k+1}=i$. 
By Lemma~\ref{lem:samepoly}, we obtain $\det D_{k+1}(t_i)=\det D_k(t_i) = F_k(t_i)\neq 0$, meaning
 $\det D_{k+1}$ is nonzero at $x=t_i$. Hence it is a nonzero polynomial and $D_{k+1}$ is invertible. It follows that $C_{k+1}$ has rank $m$ over $\mathbb C(x)$, as claimed.

Consequently, the final matrix $C_n=C_n(v_1,\dots,v_n)$ has rank $m$, and so by Lemma~\ref{lem:bernfinal}, the graph $G$ admits a Bernstein orientation. 
\section{Forests from orientations}

\begin{proof}[Proof of Theorem~\ref{thm:main}]
Given $G=([n],E)$ and its Bernstein ordering $(v_1,\dots,v_n)$, let $G^s$ be the split graph. We shall define a sequence of graphs $G^s=G_1,G_2,\dots, G_{n-1}$ with the following properties. 
\begin{enumerate}
	\item The vertex set of $G_t$ is 
	$$V(G_t)=\{v_1^R\} \mathbin{\raisebox{-0.2ex}{\scalebox{1.2}{$\cup$}}} \{v_i^R,v_i^B: 2\leq i\leq t\} \mathbin{\raisebox{-0.2ex}{\scalebox{1.2}{$\cup$}}} \{v_j^-,v_j^+:t<j<n\} \mathbin{\raisebox{-0.2ex}{\scalebox{1.2}{$\cup$}}}\{v_n^-\}.$$
	\item Ignoring super-indices, $E(G_t)$ coincides with $E(G)$. 
	\item Every edge of $G_t$ is of one of the following types: 
	$$v_i^Rv_j^R, \ v_i^Bv_j^B, \ v_i^Rv_j^-, \ v_i^Bv_j^-, \ v_i^+v_j^- \ \ \ (i<j).$$
	\item For all $2\leq i\leq t$ at most one of $v_i^R$ and $v_i^B$ sends edges to vertices with larger sub-index. 

	\item $G_t$ is a forest.
\end{enumerate}
Note that $G^s=G_1$ (using $v_1^R=v_1^+$) indeed satisfies the above conditions, where (5) holds due to the Bernstein property. On the other hand, the final graph $G_{n-1}$ defines a vertex colouring of $G$: colour each $v_i$ red if in $G_{n-1}$ the vertex $v_i^R$ sends forward edges, and colour $v_i$ blue otherwise. By (4), this vertex colouring is well-defined, and, by (2)--(4), $G_{n-1}$ is the split graph $G^c$ (using $v_n^-=v_n^{RB}=v_n^R=v_n^B$) of the resulting lexicographic edge-colouring of $G$. By (5), $G^c$ is a forest, and thus we obtain a $2$-ocf colouring of $G$. 

We construct the claimed sequence of graphs inductively. Suppose we have constructed $G_{t-1}$, and we aim to construct $G_t$. Their stated vertex sets differ only in the sub-index $t$, where $G_{t-1}$ has $v_t^-$ and $v_t^+$, whereas $G_t$ should have $v_t^R$ and $v_t^B$. 

Suppose, in $G_{t-1}$ there is a path $P$ between $v_t^-$ and $v_t^+$. The neighbour of $v_t^-$ on $P$ is a vertex $v_k^R$ or $v_k^B$, for some $k<t$. Suppose it is $v_k^R$, and let 
$$\Gamma=\{v_i^B: v_i^Bv_t^-\in E(G_{t-1})\}.$$
We set $(v_t^R,v_t^B):=(v_t^-,v_t^+)$, replace every edge $v_i^Bv_t^-$ with $v_i^Bv_t^B$, and let $G_t$ be the resulting graph. It satisfies properties (1)--(4) straightforwardly, so it remains to be checked that $G_t$ is a forest. 

Structurally, we took the forest $G_{t-1}$, its vertex $v_t^-$, and for a subset of its neighbours $\Gamma$ we switched their adjacency from $v_t^-$ to a different vertex $v_t^+$. In general, this yields another forest if and only if none of the neighbours lay in the same component of $G_{t-1}-v_t^-$ as $v_t^+$. This is the case here, as the path $P$ from $v_t^-$ to $v_t^+$ starts with a vertex $v_k^R\notin \Gamma$. Hence, $G_t$ is indeed a forest.    

If the neighbour of $v_t^-$ is some $v_k^B$, we proceed symmetrically: set $(v_t^R,v_t^B):=(v_t^+,v_t^-)$, replace every edge $v_i^Rv_t^-$ with $v_i^Rv_t^R$, and let $G_t$ be the resulting graph. The proof that $G_t$ is analogous. 

If $v_t^-$ and $v_t^+$ are in different components of $G_{t-1}$, we may use either method. So, for consistency, proceed like in the first case: let $(v_t^R,v_t^B):=(v_t^-,v_t^+)$,  replace every edge $v_i^Bv_t^-$ with $v_i^Bv_t^B$, call the resulting graph $G_t$. Again, the proof that $G_t$ is a forest is as in the first case.
\end{proof}
\begin{proof}[Proof of Corollary~\ref{cor:equiv}]
Implication $(i)\Rightarrow(ii)$ is the hard direction of  Theorem~\ref{thm:Bernstein} (Bernstein's theorem), of which we gave an elementary proof in Section~\ref{sec:bern}. Implication $(ii)\Rightarrow(iii)$ is immediate from Theorem~\ref{thm:main}. Finally, the implication $(iii)\Rightarrow (i)$ was proved combinatorially in~\cite{BDGGL}. Alternatively, it follows by the UFP (unique forest partition) approach of~\cite{TyomkynPlane} by taking a $2$-ocf colouring and orienting every edge backwards.  
\end{proof}	
\begin{proof}[Proof of Theorem~\ref{thm:sourcesink}]
Let $G=([n],E)$ be an $\mathcal{H}_2$-independent graph. Since the assertion is preserved under taking subgraphs, we may assume that $G$ is actually an $\mathcal{H}_2(n)$-base, i.e. that $|E|=2n-3$. Then every Bernstein orientation has a unique source and a unique sink (otherwise adding any directed edge between two sources or two sinks would give a Bernstein orientation on more edges). 

We first show that any given vertex $r$ of $G$ is the first vertex of some Bernstein ordering. To see this, take two copies $G_1$ and $G_2$ of $G$ sharing the vertex $r$ and disjoint otherwise; let $H$ be the resulting graph. By Corollary~\ref{cor:equiv}, $G$ has a $2$-ocf colouring. So, choose the same $2$-ocf colouring in $G_1$ and $G_2$, and they combine to a $2$-ocf colouring of $H$ via any ordering simultaneously extending those of $G_1$ and $G_2$. Hence, again by Corollary~\ref{cor:equiv}, $H$ admits a Bernstein ordering $B$, generating a Bernstein orientation of $H$, and by restriction also of $G_1$ and $G_2$. Since $G_1$ and $G_2$ are bases, their split graphs $G_1^s$ and $G_2^s$ with respect to $B$ are trees.  

Suppose that $r$ is neither the first nor the last vertex of $G_1$ in $B$. Then $G_1^s$ contains vertices $r^-$ and $r^+$ connected by a path. The same path connects these vertices in $H^s$. Symmetrically, if $r$ is neither the first nor the last vertex of $G_2$ in $B$, then in $H^s$ the vertices $r^-$ and $r^+$ are joined by a path using only the vertices of $G_2^s$. Together, these two paths would form a cycle in $H^s$, contradicting the Bernstein orientability. Therefore, $r$ is the first or the last vertex in one of $G_1$ and $G_2$, say in $G_1$. Reversing $B$ if needed we may assume $r$ is the first vertex of $G_1$, a copy of $G$, in its Bernstein ordering $B$.

Now let $s,t$ be two distinct vertices of $G$. By the previous argument we may choose a Bernstein ordering of $G$ with $s$ as the first vertex. By Theorem~\ref{thm:main}, $G$ has a $2$-ocf colouring with the same vertex ordering, and let us assume that in that colouring $s$ is red. Since $G$ is a base, the red edges form a spanning tree and the blue ones form a spanning tree on $[n]\setminus \{s\}$. 

Take now two copies $G_1$ and $G_2$ of $G$ sharing the vertex $s$ and disjoint otherwise; let $H$ be the resulting graph. The $2$-ocf colourings of $G_1$ and $G_2$ combine to a $2$-ocf colouring of $H$ with $s$ as the first vertex. Add a new vertex $x$ immediately after $s$. Let $t_1$ and $t_2$ be the copies of $t$ in $G_1$ and $G_2$ respectively, and add the edges $sx, xt_1, xt_2$; let $H'$ be the resulting graph. It has $2n$ vertices and $2n-3+2n-3+3=4n-3$ edges.
Colour $x$ blue, and the edges  $sx, xt_1, xt_2$ red, blue and blue, respectively; this gives a $2$-ocf colouring of $H'$. Hence, $H'$ is an $\mathcal{H}_2$-base. 

Therefore, $H'$ has a Bernstein orientation with the unique source $s$ and a unique sink. Its restrictions to each $G_i$ both have $s$ as the unique source and a vertex $q_i$ as the unique sink. If $q_i\neq t_i$ then $q_i$ is a sink of $H'$ since $q_i$ has the same neighbours in $H'$ as in $G_i$. So, since $H'$ has a unique sink, we must have $q_i=t_i$ for some $i$, say $q_1=t_1$. Then, restricting the Bernstein ordering of $H'$ to $G_1$ readily gives a Bernstein ordering of the latter in which $s$ is the first and $t$  the last vertex. 
\end{proof}

\section{Concluding remarks}

In Theorem~\ref{thm:main} and Corollary~\ref{cor:equiv} we proved the equivalence between Bernstein-orientability and $2$-ocf colourability of a graph. Still, there is one subtle point that needs to be addressed -- the Bernstein orientability is in some sense a stronger property. Namely, given a Bernstein ordering, Theorem~\ref{thm:main} constructs a $2$-ocf colouring with the same ordering. However, the converse is not true -- there exist $2$-ocf colourings that do not arise this way. Below is an example

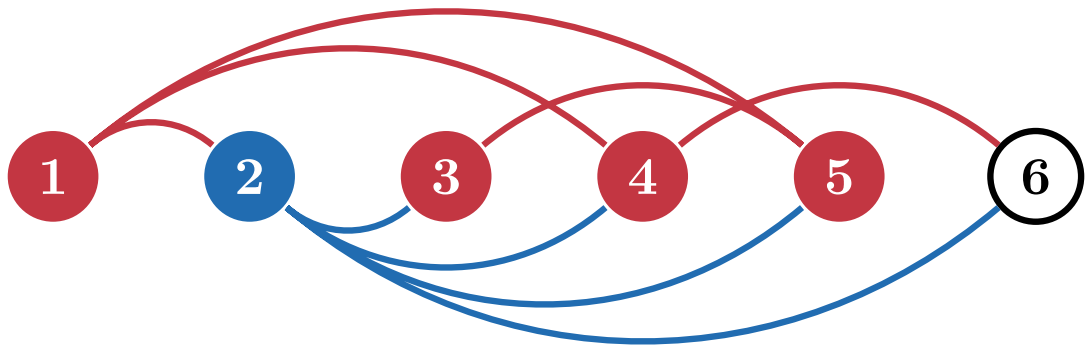
\begin{figure}[htbp]
	\centering
	\definecolor{cubeRed}{HTML}{C33642}
	\definecolor{cubeBlue}{HTML}{216CB1}
	\begin{tikzpicture}[
		line width=1.2pt,
		every node/.style={
			circle,
			minimum size=6mm,
			inner sep=0pt,
			font=\small\bfseries,
			text=white
		}
		]
		\node[fill=cubeRed]  (v1) at (0,0) {1};
		\node[fill=cubeBlue] (v2) at (1.3,0) {2};
		\node[fill=cubeRed]  (v3) at (2.6,0) {3};
		\node[fill=cubeRed]  (v4) at (3.9,0) {4};
		\node[fill=cubeRed]  (v5) at (5.2,0) {5};
		\node[draw=black,fill=white,text=black]
		(v6) at (6.5,0) {6};
		
		\draw[cubeRed]
		(v1) to[bend left=40] (v2)
		(v1) to[bend left=40] (v4)
		(v1) to[bend left=40] (v5)
		(v3) to[bend left=40] (v5)
		(v4) to[bend left=40] (v6);
		
		\draw[cubeBlue]
		(v2) to[bend right=40] (v3)
		(v2) to[bend right=40] (v4)
		(v2) to[bend right=40] (v5)
		(v2) to[bend right=40] (v6);
	\end{tikzpicture}
		\caption{A $2$-ocf colouring not generated by any Bernstein orientation.}
\end{figure}
Any Bernstein ordering $(v_1,\dots,v_6)$ generating this $2$-ocf colouring must have $v_1=1$ and $v_2=2$. This immediately gives a contradiction by the alternating trail $1\rightarrow 5\leftarrow 2\rightarrow 4\leftarrow 1$. 
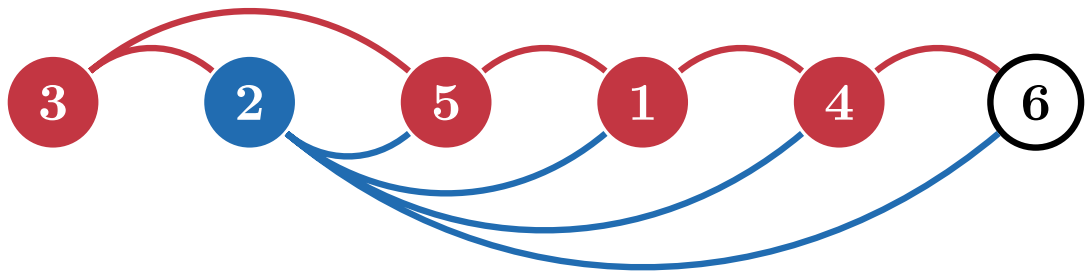
\begin{figure}[htbp]
	\centering
	\definecolor{cubeRed}{HTML}{C33642}
	\definecolor{cubeBlue}{HTML}{216CB1}
	\begin{tikzpicture}[
		line width=1.2pt,
		every node/.style={
			circle,
			minimum size=6mm,
			inner sep=0pt,
			font=\small\bfseries,
			text=white
		}
		]
		\node[fill=cubeRed]  (v3) at (0,0) {3};
		\node[fill=cubeBlue] (v2) at (1.3,0) {2};
		\node[fill=cubeRed]  (v5) at (2.6,0) {5};
		\node[fill=cubeRed]  (v1) at (3.9,0) {1};
		\node[fill=cubeRed]  (v4) at (5.2,0) {4};
		\node[draw=black,fill=white,text=black]
		(v6) at (6.5,0) {6};
		
		\draw[cubeRed]
		(v3) to[bend left=40] (v2)
		(v3) to[bend left=40] (v5)
		(v5) to[bend left=40] (v1)
		(v1) to[bend left=40] (v4)
		(v4) to[bend left=40] (v6);
		
		\draw[cubeBlue]
		(v2) to[bend right=40] (v5)
		(v2) to[bend right=40] (v1)
		(v2) to[bend right=40] (v4)
		(v2) to[bend right=40] (v6);
	\end{tikzpicture}
	\caption{A $2$-ocf colouring of the same graph generated by a Bernstein orientation.}
\end{figure}


\begin{thebibliography}{99}
\bibitem{Bernstein}
D. I. Bernstein,
\emph{Completion of tree metrics and rank 2 matrices},
Linear Algebra Appl. \textbf{533} (2017), 1--13.	
	
\bibitem{BCDZ}
J. Brakensiek, Y. Chen, M. Dhar and Z. Zhang,
\emph{From random to explicit via subspace designs with applications
	to local properties and matroids},
in Proceedings of the 58th Annual ACM Symposium on Theory of Computing
(STOC 2026), 619--630.
	
\bibitem{BDGGL}
J. Brakensiek, M. Dhar, J. Gao, S. Gopi and M. Larson,
\emph{Rigidity matroids and linear algebraic matroids with applications to matrix completion and tensor codes},
Combinatorica \textbf{46} (2026), Article 15.

\bibitem{Chwiedziuk26}
O.~Chwiedziuk,
Problems in weak saturation and related matroids,
Master's thesis, Charles University,
Faculty of Mathematics and Physics, 2026.

%


\bibitem{CJJT}
J. Cruickshank, B. Jackson, T. Jord\'an and S. Tanigawa,
\emph{Rigidity of graphs and frameworks: a matroid theoretic approach},
in Surveys in Combinatorics 2026 (A. Gagarin, R. Behrend, M. Lettington and I. Aliev, eds.),
London Math. Soc. Lecture Note Ser. \textbf{505}, Cambridge University Press, 2026, 189--230.


\bibitem{CRS}
L. Crespo Ruiz and F. Santos,
\emph{Bar-and-joint rigidity on the moment curve coincides
	with cofactor rigidity on a conic},
Combinatorial Theory \textbf{3} (2023), no.~1, Paper No.~15.

\bibitem{Graver1991}
J.~E. Graver,
Rigidity matroids,
SIAM J. Discrete Math. \textbf{4} (1991), 355--368.

\bibitem{JT}
B. Jackson and S. Tanigawa,
\emph{Maximal matroids in weak order posets},
J. Combin. Theory Ser. B \textbf{165} (2024), 20--46.

\bibitem{Kalai85}
G.~Kalai,
Hyperconnectivity of graphs,
Graphs Combin. \textbf{1} (1985), 65--79.

\bibitem{KNN}
G. Kalai, E. Nevo and I. Novik,
\emph{Bipartite rigidity},
Trans. Amer. Math. Soc. \textbf{368} (2016), 5515--5545.

%

\bibitem{SingerCucuringu10}
A.~Singer and M.~Cucuringu,
Uniqueness of low-rank matrix completion by rigidity theory,
SIAM J. Matrix Anal. Appl. \textbf{31} (2010), no.~4, 1621--1641.
\url{https://doi.org/10.1137/090750688}.

\bibitem{SpeyerSturmfels04}
D.~Speyer and B.~Sturmfels,
The tropical Grassmannian,
Adv. Geom. \textbf{4} (2004), no.~3, 389--411.
\url{https://doi.org/10.1515/advg.2004.023}.

\bibitem{Tyomkyn}
M. Tyomkyn,
\emph{Linear matroid products: a synthetic approach},
\href{https://arxiv.org/abs/2609.16747}{arXiv:2609.16747v2}, 2026.

\bibitem{TyomkynPlane}
M. Tyomkyn,
\emph{On plane rigidity matroids},
\href{https://arxiv.org/abs/2602.11892}{arXiv:2602.11892v2},
2026.

\bibitem{Yu17}
J.~Yu,
Algebraic matroids and set-theoretic realizability of tropical varieties,
J. Combin. Theory Ser. A \textbf{147} (2017), 41--45.
\end{thebibliography}
\end{document}